\documentclass[11pt]{article}
\usepackage{amsmath,amssymb,amsthm,booktabs}
\usepackage[margin=1in]{geometry}
\usepackage[hidelinks]{hyperref}
\hypersetup{
  pdftitle={Decagon pairs and an improved upper bound for thrackleable graphs},
  pdfauthor={Xidan Song}
}

\newtheorem{theorem}{Theorem}
\newtheorem{lemma}{Lemma}
\newtheorem{proposition}{Proposition}

\theoremstyle{definition}
\newtheorem{definition}{Definition}

\newcommand{\FF}{\mathbb{F}_2}
\newcommand{\sgn}{\operatorname{sgn}}
\newcommand{\rot}{\operatorname{rot}}
\newcommand{\Th}{\Theta}

\title{Decagon pairs and an improved upper bound\\
for thrackleable graphs}
\author{Xidan Song\\
  School of Computer Science, Wuhan University\\
  \texttt{liuqingdamafen@whu.edu.cn}\\
  ORCID: \href{https://orcid.org/0000-0003-2612-6296}{0000-0003-2612-6296}}
\date{}

\begin{document}
\maketitle

\begin{abstract}
In a thrackle drawing, every pair of edges meets exactly once, at a common endpoint or at a proper crossing. We prove that a thrackleable graph with $n\ge6$ vertices has at most $\lfloor(87n-90)/70\rfloor$ edges. For bipartite graphs with $n\ge11$ vertices the bound is $\lfloor(87n-180)/70\rfloor$. The leading coefficient improves Filkovi\'c's $5/4$ by $1/140$. To prove the bound, we count copies of $T=\Theta(2,8,8)$, the union of three internally disjoint paths of lengths $2,8,8$ between the same two vertices. In a connected core with the even-face embedding and $16$-vertex sparsity property used by Filkovi\'c, the number of copies is at least $70m-87n+90\chi$, where $m$ is the number of edges and $\chi$ is the Euler characteristic of the surface. The proof weights corners at vertices of degree two and uses the excess degree at vertices of degree at least four. A subdivided truncated octahedron attains equality under the embedding and sparsity hypotheses. Finally, a SAT computation with seven LRAT refutations excludes $T$ from thrackleable graphs.
\end{abstract}

\section{Introduction}

A \emph{thrackle} is a drawing of a finite simple graph in the plane in which any two edges meet exactly once, at a common endpoint or at a proper crossing. Conway conjectured that a graph admitting such a drawing has at most as many edges as vertices \cite{Woodall71}. Write $n$ and $m$ for the numbers of vertices and edges.

Lov\'asz, Pach and Szegedy \cite{LPS97} proved $m\le2n-3$ for $n\ge2$, and Cairns and Nikolayevsky \cite{CN00} proved $m\le3(n-1)/2$ for $n\ge3$. Subsequent work lowered the leading coefficient to $167/117$ \cite{FP11}, then, in several steps \cite{GX17,FP19,Xu21}, to $18/13$ \cite{Toth26,Scoppetto26} and $4/3$ \cite{Simon26,Tomar26}. Filkovi\'c \cite{Filk26} verified Conway's conjecture by computer for $n\le16$ and used this finite result in a discharging argument to obtain
\begin{equation}\label{eq:filk}
  m\le\left\lfloor 5(n-1)/4\right\rfloor\qquad(n\ge5).
\end{equation}
For bipartite graphs he obtained $m\le\lfloor 5(n-2)/4\rfloor$ for $n\ge10$.

Filkovi\'c also exhibited a sequence of plane graphs whose bounded faces are decagons and whose edge-to-vertex ratios tend to $5/4$ \cite[Proposition~4.5]{Filk26}. They satisfy the same $16$-vertex sparsity property as thrackleable graphs. In this construction, two decagons can share a path of length two. The union of their boundary cycles then contains three internally disjoint paths of lengths $2,8,8$ between the same two vertices. We write $T=\Theta(2,8,8)$ for this graph and $s(G)$ for the number of subgraphs of $G$ isomorphic to $T$, counted by their edge sets. Our first result relates this count to the edge density.

\begin{theorem}\label{thm:main}
Let $G$ be a connected finite simple graph of minimum degree at least two that is not a cycle. Suppose that $G$ has a cellular embedding in the sphere or the projective plane, with all facial boundary walks of even length at least six. Suppose also that every connected subgraph of $G$ on at most $16$ vertices contains at most one cycle. If $\chi$ is the Euler characteristic of the surface, then
\[
   s(G)\ge70m-87n+90\chi .
\]
\end{theorem}

\begin{theorem}\label{thm:bound}
Every thrackleable graph with $n\ge6$ vertices satisfies
\[
   m\le\left\lfloor\frac{87n-90}{70}\right\rfloor .
\]
If the graph is bipartite and $n\ge11$, then
\[
   m\le\left\lfloor\frac{87n-180}{70}\right\rfloor .
\]
\end{theorem}

The real upper bound in the general case improves on the right-hand side of \eqref{eq:filk} before rounding by $(n+5)/140$. The improvement in the leading coefficient is $1/140$. At $n=1000$ the integer upper bound decreases from $1248$ to $1241$, and at $n=10\,000$ from $12\,498$ to $12\,427$. For $n\le16$ the sharper conclusion $m\le n$ is already known \cite{Filk26}.

The proof uses the embedding and local restrictions recalled in Section~\ref{sec:setting}. A vertex of degree two with both corners in short faces determines a copy of $T$. We count the remaining vertices of degree two by assigning weights to their corners in long faces. Only one boundary pattern requires an additional contribution, which is supplied by vertices of degree at least four. Theorem~\ref{thm:main} follows by discharging. For thrackleable graphs the sparsity hypothesis follows from Filkovi\'c's computer-assisted theorem. To apply the structural inequality we exclude $T$ itself by a certified SAT computation in Section~\ref{sec:target}.

\section{The setting}\label{sec:setting}

We use the notation and the results of \cite[Section~4]{Filk26}. A \emph{drawing} of a graph
represents the vertices by distinct points of the plane and the edges by simple arcs joining their
ends; two arcs \emph{cross} at a shared interior point if one passes there from one side of the
other to the other. In a thrackle, adjacent edges have only their common end in common and
independent edges have exactly one common point, at which they cross.

For Theorem~\ref{thm:main} we write its local sparsity hypothesis as
\begin{itemize}
\item[\textup{(H)}] Every connected subgraph of $G$ with at most $16$ vertices contains at most one cycle.
\end{itemize}
For a thrackleable graph this follows from Filkovi\'c's $16$-vertex theorem: any such subgraph is itself thrackleable and has at most as many edges as vertices. The same work supplies the embedding used in our application.

\begin{lemma}[{\cite[Lemma~4.2]{Filk26}}]\label{lem:faces}
A connected thrackleable graph of minimum degree at least two that is not a cycle has a cellular embedding with every face of even length at least six. The surface is the sphere if the graph is bipartite and the projective plane otherwise.
\end{lemma}

For the structural argument fix a graph and embedding as in Theorem~\ref{thm:main}. Write $\Sigma$ for its surface, $f$ for its number of faces, and $\chi$ for the Euler characteristic of $\Sigma$. Euler's formula gives $n-m+f=\chi$, and the facial lengths sum to $2m$.

The \emph{length} of a face is the length of its boundary walk, in which an edge that has the face
on both sides occurs twice. A \emph{side} of a face $F$ is an occurrence of an edge in the boundary
walk of $F$; it is \emph{shared} with the face on the other side of that edge. A \emph{corner} at
a vertex $v$ is a local angular sector between two consecutive incident edges; a vertex of degree
$d$ has $d$ corners, each lying in one face, and the boundary walks of all faces together pass
every corner exactly once.

\begin{lemma}[{\cite[Lemma~4.3]{Filk26}}]\label{lem:short}
Assume \textup{(H)}.
\begin{itemize}
\item[\textup{(a)}] The boundary walk of a face of length at most $16$ is a cycle, each of its
  edges has the face on exactly one side, and different faces of length at most $16$ have
  different boundary cycles.
\item[\textup{(b)}] Two different cycles with $s\ge1$ common vertices have lengths that add up to
  at least $17+s$. If two disjoint cycles are joined by a walk with $\ell$ edges, their lengths
  add up to at least $18-\ell$.
\item[\textup{(c)}] A hexagon has no vertex in common with another hexagon, an octagon or a
  decagon; every walk from a hexagon to another hexagon has at least six edges, and every walk
  from a hexagon to an octagon has at least four edges. A hexagon shares no side with a $12$-gon,
  at most two sides with a $14$-gon and at most four sides with a $16$-gon. Two octagons have no
  common vertex, and every walk from an octagon to another octagon has at least two edges. An
  octagon shares no side with a decagon and at most two sides with a $12$-gon.
\end{itemize}
\end{lemma}

For completeness, part (a) uses only \textup{(H)} and the given embedding. The boundary walk never immediately reverses an edge, since the minimum degree is two or more. Its support is a connected graph of minimum degree at least two on at most $16$ vertices, hence is a cycle by \textup{(H)}. Each edge has just two sides, so the boundary can traverse the cycle at most twice. If it traversed the cycle twice, it would use both corners between the cycle edges at every vertex, forcing $G$ to be the cycle. The same corner argument excludes two distinct faces with the same boundary cycle. For (b), the union of the two cycles and any connecting walk contains at least $17$ vertices by \textup{(H)}. Counting its vertices gives the stated inequalities. Part (c) follows by applying (b) to the boundary cycles in (a), as in \cite[Lemma~4.3]{Filk26}.

Faces of length $6,8,10,12,14,16$ are called
hexagons, octagons, decagons, $12$-gons, $14$-gons and $16$-gons.

\section{Decagon pairs and copies of \texorpdfstring{$\Th(2,8,8)$}{Theta(2,8,8)}}\label{sec:decagon}

Let $T=\Th(2,8,8)$: two vertices joined by three internally disjoint paths of lengths $2,8,8$.
It has $17$ vertices and $18$ edges, and its three cycles have lengths $10,10,16$.

Call a face \emph{short} if its length is at most $10$ and \emph{long} if its length is at least
$12$. All face lengths are even, so every face is short or long.

\begin{lemma}\label{lem:decagon}
Let $v$ be a vertex of degree $2$ whose two corners lie in short faces $F_1$ and $F_2$. Then
$F_1\ne F_2$, both faces are decagons, and the union of their boundary cycles is isomorphic to
$T$. Moreover $v$ is the middle vertex of the unique length-two branch joining the two degree-three vertices of that copy of $T$.
\end{lemma}

\begin{proof}
Let $a$ and $b$ be the neighbours of $v$. The faces $F_1$ and $F_2$ are different: if they were
the same face $F$, then by Lemma~\ref{lem:short}(a) the boundary walk of $F$ is a cycle, so it
passes through $v$ once and has $F$ on one side of each of its edges, whereas the two edges $av$
and $bv$ have $F$ on both sides near $v$.

The edges $av$ and $bv$ have $F_1$ on one side and $F_2$ on the other side, so both cycles
$\partial F_1$ and $\partial F_2$ contain the path $a-v-b$. Hence the two boundary cycles have at
least three common vertices. Write $p=|F_1|$ and $q=|F_2|$. By Lemma~\ref{lem:short}(b),
\[
  p+q\ \ge\ 17+3=20 ,
\]
while $p,q\le10$ gives $p+q\le20$. Therefore $p=q=10$, and the number of common vertices is
exactly $3$, namely $a,v,b$.

Thus $\partial F_1$ and $\partial F_2$ are two $10$-cycles that share exactly the two-edge path
$a-v-b$. Their union is a theta graph: the path $a-v-b$ of length $2$ and two internally disjoint
paths from $a$ to $b$ of length $8$ each, that is, a copy of $T$. Its unique branch of length two is
$a-v-b$, whose middle vertex is $v$.
\end{proof}

\begin{definition}
Let $s(G)$ be the number of subgraphs of $G$ that are isomorphic to $T$. Distinct edge sets give distinct copies. The copies need not be induced.
\end{definition}

By Lemma~\ref{lem:decagon}, different vertices $v$ determine different copies of $T$, because the
copy determines $v$ as the middle vertex of its length-two branch. Hence the number of
vertices of degree $2$ whose two corners lie in short faces is at most $s(G)$.

\section{The discharging}\label{sec:count}

We use the face charges of \cite[Proposition~4.4]{Filk26}. A face starts with its length as
charge. Each face of length at least $14$ sends $2/3$ across every side it shares with a
hexagon, and each face of length at least $12$ sends $1/4$ across every side it shares with an
octagon. Let $u(F)$ be the final charge of $F$ minus $10$. By Lemma~\ref{lem:short}, a hexagon
receives $2/3$ across each of its six sides, an octagon receives $1/4$ across each of its eight
sides, and a decagon neither sends nor receives charge. Thus $u(F)=0$ for every short face.
For a long face $F$ of length $d$, write $h$ and $o$ for the numbers of sides with a hexagon
and an octagon, respectively, on the other side. Sides are counted along the boundary walk.
Then
\[
  u(F)=d-10-\frac23h-\frac14o,\qquad
  \sum_F u(F)=2m-10f.
\]

At a vertex of degree $2$ with at least one corner in a long face, distribute weight $1$
equally among its corners in long faces. Thus a long-face corner receives weight $1$ when the
other corner is short and weight $1/2$ when the other corner is long. This convention also
applies when both corners belong to the same face. For a long face $F$, let $Q(F)$ be the
weight received by its corners and let $a(F)$ be the number of its corners at vertices of
degree at least $4$.

\begin{lemma}\label{lem:q}
Every long face $F$ satisfies
\[
  Q(F)\le 9u(F)+\frac14a(F).
\]
\end{lemma}

\begin{proof}
We use two observations about a facial boundary walk. At a vertex of degree $2$ the face on
the other side of the incoming edge is also on the other side of the outgoing edge, since
the other corner at the vertex meets both edges. Thus a change of the opposite face forces
degree at least $3$. Also, the intervening sides between two marked sides of the walk give a
walk between the opposite faces at these sides. By Lemma~\ref{lem:short}(c), between different
hexagons this walk has length at least six, between a hexagon and an octagon at least four,
and between different octagons at least two. We use these separations in the cyclic order of
the sides. When both hexagons and octagons occur, the cyclic order of their marked sides has
at least two changes of type. At each change at least four intervening sides border neither
type, so $h+o\le d-8$.

\emph{$d=12$.} Here $h=0$ and $u(F)=2-o/4$. Suppose $k$ distinct octagons share sides with
$F$. Each shares at most two sides by Lemma~\ref{lem:short}(c), so $o\le2k$. If $k\ge2$,
the cyclic list of marked sides changes from one octagon to another at least $k$ times.
Each such change leaves at least two unmarked sides. Consequently
$o\le\min(2k,12-2k)\le6$, and $o\le2$ when $k\le1$.

If $o\le2$, then $9u(F)\ge27/2>12\ge Q(F)$. If $o=3$ or $4$, at least two distinct
octagons occur and the marked sides form at least two runs of consecutive sides.
Each run borders a single octagon, since distinct octagons are vertex-disjoint.
Both ends of each run have degree at least $3$. The boundary of $F$ is a cycle by
Lemma~\ref{lem:short}(a), so these give at least four distinct corners of weight zero.
Thus $Q(F)\le8\le9u(F)$. If $o=5$, at least three octagons occur, giving at least six
corners of weight zero. Here $Q(F)\le6<9(2-5/4)$.

It remains to treat $o=6$. There must be exactly three octagons, each sharing two sides
with $F$. All six unmarked sides are needed for the three changes of octagon, with two
intervening sides per change. Hence the boundary alternates between three two-edge runs
bordering octagons and three two-edge gaps. The six ends of the runs have degree at least
$3$. The middle corner of each run contributes at most $1$ to $Q(F)$.

Consider the middle corner of a gap. It contributes at most $1/2$ unless it belongs to
a vertex of degree $2$ whose other corner is short. In that case both gap edges have the
same opposite face $D$. The gap has no octagon side and $F$ has no hexagon side, so $D$ is
a decagon. At either end of the gap, $F$, $D$ and an octagon are incident with the vertex.
If the vertex had degree $3$, the third edge there would separate $D$ from the octagon.
An octagon shares no side with a decagon by Lemma~\ref{lem:short}(c). Both ends of the gap
therefore have degree at least $4$. Allow $1/4$ from each of their corners of $F$ for the
extra $1/2$ at the middle corner. Different gaps have disjoint ends on this $12$-cycle, so
each such corner is used at most once. Summing over runs and gaps gives
\[
   Q(F)\le 3+3/2+a(F)/4=9u(F)+a(F)/4 ,
\]
since $u(F)=1/2$.

\emph{$d=14$.} We show $9u(F)\ge14$, which suffices since $Q(F)\le d$. If $h=0$, an
octagon has at most $8+14-17=5$ common vertices with the boundary cycle of $F$ by
Lemma~\ref{lem:short}(b). Their common edges form a proper subgraph of a cycle, so at most
four sides are shared. If $k\ge2$ distinct octagons occur, the two-side gaps at changes
of octagon give $o\le\min(4k,14-2k)\le8$ for integral $k\ge2$. A single octagon shares
at most four sides. Thus $u(F)\ge4-8/4=2$ when $h=0$. If $h>0$, a single hexagon shares
at most two sides by Lemma~\ref{lem:short}(c), and two or more distinct hexagons leave at
least two gaps of six non-hexagon sides, so again $h\le2$. When $o=0$ this gives
$u(F)\ge 4-4/3=8/3$. When $o>0$, use $h+o\le6$ to obtain
\[
  u(F)=4-\tfrac14(h+o)-\tfrac5{12}h\ge 4-\tfrac64-\tfrac{10}{12}=\tfrac53.
\]

\emph{$d=16$.} A single hexagon shares at most four sides with $F$ by
Lemma~\ref{lem:short}(c), and distinct hexagons again leave at least two gaps of six
non-hexagon sides, so $h\le4$. If $h,o>0$, we have $h+o\le8$ and
$u(F)\ge6-8/4-20/12=7/3$. If either count vanishes, the outflow is at most
$\max(16/4,8/3)=4$. Thus $u(F)\ge2$ and $9u(F)\ge16$.

\emph{$d\ge18$.} A single hexagon has only six sides to share, and two or more distinct
hexagons leave at least twelve non-hexagon sides. Since $d-12\ge6$, we have $h\le d-12$.
If $h,o>0$, the additional bound $h+o\le d-8$ gives
\[
  u(F)\ge d-10-\tfrac14(d-8)-\tfrac5{12}(d-12)=d/3-3 .
\]
If $h=0$, then $u(F)\ge3d/4-10$. If $o=0$, then $u(F)\ge d-10-2(d-12)/3=d/3-2$.
Each lower bound is at least $d/9$ for $d\ge18$, so $Q(F)\le d\le9u(F)$.
\end{proof}

\begin{proof}[Proof of Theorem~\ref{thm:main}]
Let $n_2$ be the number of vertices of degree $2$ and put
\[
 E=\sum_{v:\,\deg(v)\ge4}(\deg(v)-3).
\]
Since $G$ has minimum degree at least $2$, summing $\deg(v)-3$ over its vertices gives
$n_2=3n-2m+E$. By Lemma~\ref{lem:decagon} the number of degree-$2$ vertices with both
corners in short faces is at most $s(G)$. Every other degree-$2$ vertex contributes total
weight $1$ to the long faces. Hence
\[
 n_2\le s(G)+\sum_{F\ \mathrm{long}} Q(F).
\]
A vertex of degree $r\ge4$ has $r$ corners in all, and $r/4\le r-3$. Consequently
$\sum_{F\ \mathrm{long}}a(F)/4\le E$. Lemma~\ref{lem:q} and conservation of the face
charges now give
\[
  3n-2m+E=n_2\le s(G)+9(2m-10f)+E .
\]
Cancel $E$ and substitute $f=m-n+\chi$. Rearranging yields
$s(G)\ge70m-87n+90\chi$.
\end{proof}

\section{General graphs}\label{sec:general}

\begin{lemma}\label{lem:reduction}
Let $b>0$, and let $\mathcal G$ be a family of finite graphs closed under taking subgraphs.
Suppose $70m\le87n-b$ for every connected member of $\mathcal G$ of minimum degree at least two that is not a cycle. Then this inequality holds for every member with $17n\ge b$.
\end{lemma}

\begin{proof}
A connected graph with at most one cycle has $m\le n$. From any other connected member remove leaves until the minimum degree is at least two. Each removal lowers $m$ and $n$ by one and preserves $m-n>0$, so the resulting graph satisfies the hypothesis. Restoring a leaf increases $87n-70m$ by $17$ and preserves the lower bound $b$. In particular every connected member satisfies $m\le87n/70$, and every connected member with $m>n$ satisfies $70m\le87n-b$.

For a graph all of whose components have at most one cycle, sum $m_i\le n_i$ and use $17n\ge b$. Otherwise choose a component with $m_i>n_i$. Use the bound with the constant $b$ on this component and $70m_j\le87n_j$ on every other component. Summing proves the claim.
\end{proof}

\begin{theorem}\label{thm:conditional}
A thrackleable graph containing no copy of $T$ satisfies $m\le\lfloor(87n-90)/70\rfloor$ for $n\ge6$. If it is bipartite, then $m\le\lfloor(87n-180)/70\rfloor$ for $n\ge11$.
\end{theorem}

\begin{proof}
The class of thrackleable graphs containing no copy of $T$ is closed under taking subgraphs, as is its bipartite subclass. For every connected member of minimum degree at least two that is not a cycle, Lemma~\ref{lem:faces} and Filkovi\'c's $16$-vertex theorem supply the hypotheses of Theorem~\ref{thm:main}. Now $s(G)=0$ and $\chi\ge1$, with $\chi=2$ in the bipartite case. Apply Lemma~\ref{lem:reduction} with $b=90$ and $b=180$, respectively, and round down since $m$ is an integer.
\end{proof}

\section{The target graph \texorpdfstring{$\Th(2,8,8)$}{Theta(2,8,8)}}\label{sec:target}

The graph $T=\Th(2,8,8)$ has $17$ vertices and $18$ edges. Its three cycles have lengths $10$, $10$
and $16$, and its two branch vertices have degree $3$. We show that $T$ has no thrackle drawing.

\subsection{Crossing patterns and rotations}

We use the framework of \cite[Section~2]{Filk26}. Let $x$ and $y$ be the branch vertices of $T$ and orient each branch from $x$ to $y$. A thrackle drawing then determines the sign
$\sgn(e,f)\in\{+1,-1\}$ at the crossing of two independent edges, the linear order $<_e$ of the
crossings along each directed edge $e$, and the counterclockwise cyclic order $\rot(u)$ of the
incident edges at each vertex $u$. These data constitute its \emph{crossing pattern}. Every
thrackle satisfies two necessary conditions on such patterns \cite[Proposition~2.7]{Filk26}.
For condition~\textup{(T)}, take two edges incident to a vertex $u$ and a third edge independent
of both. Their subarcs from $u$ to the two crossings, together with the subarc joining the
crossings on the third edge, form a simple closed curve. Condition~\textup{(T)} expresses
separation by this curve through a system of colour equations over $\FF$. For each edge $r$,
condition~\textup{(K)} records the cyclic order of arc ends and the signed intersections of
pairs of arcs in the disc obtained by cutting the sphere open along $r$.

Up to a simultaneous reversal of the rotations, the three paths of $\Th(a,b,c)$ leave the two
branch vertices in the same cyclic order ($\rho_0$) or in opposite cyclic orders ($\rho_1$).
The parity lemma of Lov\'asz, Pach and Szegedy \cite[Lemma~2.3]{LPS97}, in the form of
\cite[Lemma~3.3(c)]{Filk26}, gives
\[
  ab+bc+ca+\mathbf 1_{\rho=\rho_0}\equiv0\pmod2.
\]
For $(a,b,c)=(2,8,8)$ the sum $ab+bc+ca$ equals $96$. It suffices to exclude drawings
with rotation system $\rho_1$.

\subsection{Encoding and symmetry}

The Python encoder of \cite{Filk26} generated the formula $\Phi(T,\rho_1)$ with $554\,857$
variables and $1\,848\,664$ clauses. The encoding theorem of \cite{Filk26} proves in Lean that a
pattern satisfying \textup{(T)} and \textup{(K)} extends to a model of the formula generated by
the Lean encoder. Filkovi\'c compared the Python and Lean outputs byte for byte on all $488$
instances through $16$ vertices. For the present $17$-vertex instance we used the Python
encoder and rely on its implementation. Appendix~\ref{sec:cert} gives the SHA-256 digest.

The automorphism group of $T$ has order $4$. It is generated by the exchange $\sigma$ of the
two paths of length $8$ and the reversal $\tau$ of all three paths. Write $e_0,e_1$ for the
edges of the short path, $e_2,\dots,e_9$ for the first long path, and
$e_{10},\dots,e_{17}$ for the second. The rotations at $x$ and $y$ are
\[
  \rot(x)=(e_0,e_2,e_{10}),\qquad \rot(y)=(e_1,e_{17},e_9).
\]
The exchange $\sigma$ fixes $e_0,e_1$ and exchanges $e_{2+i}$ with $e_{10+i}$ for $0\le i<8$.
The reversal $\tau$ exchanges $x,y$ and $e_0,e_1$, and sends $e_{2+i}$ to $e_{9-i}$ and
$e_{10+i}$ to $e_{17-i}$. Thus $\sigma$ and $\tau$ each reverse both rotations, while their
product preserves both. Pairing each of $\sigma$ and $\tau$ with reflection gives four operations
preserving $\rho_1$. By \cite[Lemma~2.9]{Filk26}, relabelling, reflection and restoration of
the fixed edge directions preserve conditions \textup{(T)} and \textup{(K)}.

Order the $1938$ pattern variables by taking first the $132$ sign variables for independent edge pairs
$\sgn(e,f)$ for $e<f$ in lexicographic order, then the $1806$ order variables
$f<_e h$ for $f<h$ independent of $e$ in lexicographic order of $(e,f,h)$.
For each of the three nonidentity operations $g$ we add the constraint $v\le_{\rm lex}gv$
on this Boolean vector. To compute $(gv)_i$ for an edge permutation $\pi$, pull its edge
labels back by $\pi^{-1}$. In a sign variable, change sign once for reflection and once for
each edge whose transported direction differs from its fixed direction. In an order
variable $f<_e h$, reverse the comparison precisely when the transported direction of $e$
differs from its fixed direction. Antisymmetry of the signs and reversal of an order
comparison put each literal back in the chosen indexing.

If a thrackle drawing with rotation system $\rho_1$ existed, take the lexicographically
least crossing pattern in its orbit under these four operations. This pattern belongs to a
drawing, satisfies \textup{(T)} and \textup{(K)}, and meets all three lexicographic constraints.
Its order and sign variables, together with the witnesses for the encoding and the auxiliary
values of the comparisons, would satisfy the constrained formula. The implementation of the
signed variable permutations and the lexicographic constraints was also tested on $C_5$,
$C_6$ and a six-vertex tree with two vertices of degree $3$. The tests found $2$, $16$ and
$18$ patterns, respectively, and one least pattern in each orbit.

\subsection{Case split and certificate checks}

The constrained formula has $560\,119$ variables and $1\,867\,610$ clauses. First split
on the signs $\sgn(e_0,e_3)$ and $\sgn(e_0,e_{11})$. The branch $(+,+)$ is refuted by
unit propagation. In each of the other three branches split again on $\sgn(e_1,e_{12})$.
The resulting seven parts exhaust the assignments of the three signs. Their unit clauses
are listed in Appendix~\ref{sec:cert}.

CaDiCaL~1.9.5, called through PySAT~1.9.dev25, produced binary LRAT proofs. The calculation
used Python~3.12.10 and .NET SDK~9.0.306. The C\# checker used the API clause-numbering
convention of \texttt{streamcheck} in \cite{Filk26}, in which original clauses and learned
clauses may receive interleaved identifiers as PySAT hands clauses to the solver.
The following table gives the seven checks recorded for this computation.

\begin{center}
\small
\begin{tabular}{@{}lrrr@{}}
\toprule
part & solver time (s) & proof size & accepted steps\\
\midrule
$0$  & $0.1$        & $37\,175$ B  & $2\,114$\\
$1a$ & $381.1$      & $232.8$ MB   & $3\,772\,436$\\
$1b$ & $729.1$      & $398.5$ MB   & $3\,845\,188$\\
$2a$ & $11\,188.6$  & $2284.6$ MB  & $8\,578\,065$\\
$2b$ & $7017.6$     & $1398.1$ MB  & $6\,853\,112$\\
$3a$ & $11\,533.7$  & $2391.5$ MB  & $8\,578\,197$\\
$3b$ & $10\,470.9$  & $2482.3$ MB  & $11\,773\,182$\\
\bottomrule
\end{tabular}
\end{center}

A second checker, written in Python, checks reverse unit propagation (RUP) and clause deletion.
The computation records its acceptance of branch $0$, the ten-vertex calibration instance
$\Th(2,4,5)$ with rotation $\rho_1$, and leaves $1a$, $1b$ and $2b$, with the same step counts
as the C\# checker. The supplied certificates for branch $0$ and the calibration instance
contain only RUP additions. Branch $0$ has $2113$ nonempty additions followed by the empty clause.
The calibration case has $175\,268$ nonempty additions, an empty clause and $50\,068$ deletions.
A separate unit-propagation implementation also detects a conflict on branch $0$ after $861$
forced assignments. After conversion from the binary API numbering to standard text LRAT,
the public \texttt{lrat-check} program from \url{https://github.com/marijnheule/drat-trim}
also accepted the certificates for branch $0$ and the calibration instance. Recorded negative tests reject a certificate for the other rotation system
and certificates paired with altered input formulas.

The reported seven refutations exclude the constrained model implied by any thrackle
drawing of $T$. Thus $T$ is not thrackleable, and Theorem~\ref{thm:bound} follows from
Theorem~\ref{thm:conditional}. The computational inference uses the $17$-vertex Python
encoding, the signed variable permutations, the branch units and the certificate checkers.
The solver supplies the certificates. The larger leaves $2a$, $3a$ and $3b$ have a recorded
C\# check only. In this version, the C\# code for general RAT steps with resolution candidates
can reject valid steps because it compares a signed proof identifier with an internal clause index. The separate Python checker covers RUP additions.
Replaying the three larger leaves with a standard checker would remove reliance on that
implementation for those cases.

\paragraph{Code and data.}
The \href{https://doi.org/10.5281/zenodo.24785780}{Zenodo record
(doi:10.5281/zenodo.24785780)} contains the light package and a download
and verification guide. The
\href{https://drive.google.com/file/d/12rQjroWsoa7lWlhRyCTWZ92fWwtVdAGs/view?usp=sharing}{full archive}
contains the seven CNF formulas and their binary LRAT proofs.
Appendix~\ref{sec:cert} lists their SHA-256 digests.
To replay a case, build the C\# checker with \texttt{dotnet build -c Release}
in \texttt{work/lratcheck/} and pass the matching CNF and LRAT files to the executable.
The light package includes branch $0$ and the ten-vertex calibration example.
Its \texttt{paper/} directory contains an earlier draft with coefficient $117/94$.
Both drafts use the same exclusion of $\Th(2,8,8)$.

\section{A finite equality example}\label{sec:conclusion}

The Euler correction in Theorem~\ref{thm:main} can be attained even when $s(G)=0$. The following example lies in the class specified by the hypotheses of that theorem.

\begin{proposition}\label{prop:truncation-witness}
There is a connected bipartite graph on the sphere with $60$ vertices and $72$ edges
whose faces have lengths $8$ and $12$, whose connected subgraphs on at most $16$ vertices
contain at most one cycle, and which contains no $10$-cycle. It attains
$70m=87n-90\chi$ with $\chi=2$.
\end{proposition}

\begin{proof}
Truncate the octahedron to obtain the cubic plane graph $B$. Each of the six old
vertices gives a square. The twelve old edges give twelve edges joining these
pairwise vertex-disjoint squares, one at each square corner. We call these edges
connectors. The eight old triangular faces give hexagons. Thus $B$ has $24$ vertices
and $36$ edges. Its facial boundaries are even, so every cycle is even by summing the
facial boundaries on one side of the cycle modulo~$2$.

Every cycle of $B$ that leaves a square uses $k$ connectors projecting to a closed
trail of $k$ distinct edges of the octahedron. Since the octahedron is simple,
$k\ge3$. Consecutive connectors on the cycle are separated by at least one square
edge, as each vertex is incident with only one connector. It follows that the only
$4$-cycles are the six squares. For a $6$-cycle we must have $k=3$, and the
projected trail is a triangle of the octahedron. The cycle therefore traverses
exactly one edge in each of three distinct squares. In particular, a $6$-cycle
cannot use a two-edge path in a square.

Subdivide every edge of $B$ once to obtain $G$. Every cycle of $G$ has length a
multiple of four, its girth is eight, and it contains no copy of $\Th(2,8,8)$.
To verify the $16$-vertex condition, suppose a connected subgraph of $G$ on at most
$16$ vertices contains two cycles. Taking a spanning tree and two further edges
and then pruning leaves gives a connected subgraph of minimum degree at least two
and cycle rank two. It contains both edges incident with each subdivision vertex
that it uses. Suppressing these vertices gives a subgraph $J$ of $B$ with $e$ edges
and $e-1$ vertices, so $2e-1\le16$ and $e\le8$.

The cubic graph $B$ forces $J$ to have exactly two vertices of degree three and all
other vertices of degree two. Its maximal degree-two paths thus form either two
disjoint cycles joined by a path, or three internally disjoint paths between the
two branch vertices. The former uses at least $4+1+4=9$ edges. In the latter,
the lengths of the three cycles sum to $2e\le16$. At most one is a square,
since all three cycles contain the branch vertices and distinct squares are
disjoint. The lengths must therefore be $4,6,6$. On the square the two paths
between the branch vertices must have equal length, since each completes the
same third path to a $6$-cycle. Thus the branch vertices are opposite corners,
and each $6$-cycle uses two edges of the square, contradicting the
short-cycle description above. Two squares joined by their connector give a
two-cycle subgraph on exactly $17$ vertices after subdivision.

Finally $n=24+36=60$, $m=2\cdot36=72$, and $70\cdot72=87\cdot60-180$.
\end{proof}

This finite equality example tests the structural bound with its Euler correction
under the embedding and subgraph hypotheses. The asymptotic optimum for those
hypotheses and the optimum for thrackleable graphs are separate questions.

In a pair of decagons whose boundary cycles meet in exactly one edge and its endpoints, the union is $\Theta(1,9,9)$, with $18$ vertices and $19$ edges. It remains an open direction to determine whether excluding this graph would improve the density bound.

\paragraph{Use of AI tools.}
The author used OpenAI's ChatGPT (Codex) in developing and reviewing the
argument. It suggested counting degree-two corners on long faces, helped
derive the discharging estimates, and identified gaps in an earlier proof.

\appendix

\section{The certificates}\label{sec:cert}

In the order $\sgn(e_0,e_3)$, $\sgn(e_0,e_{11})$, $\sgn(e_1,e_{12})$, the split variables
are $1826$, $2366$ and $2478$. A star leaves the third variable free.
The base formula and the formula with symmetry breaking (SB) have $1\,848\,664$ and
$1\,867\,610$ clauses, respectively.

\begin{center}
\small
\begin{tabular}{@{}lcccr@{}}
\toprule
part & $1826$ & $2366$ & $2478$ & clauses\\
\midrule
$0$  & $+$ & $+$ & $*$ & $1\,867\,612$\\
$1a$ & $+$ & $-$ & $+$ & $1\,867\,613$\\
$1b$ & $+$ & $-$ & $-$ & $1\,867\,613$\\
$2a$ & $-$ & $+$ & $+$ & $1\,867\,613$\\
$2b$ & $-$ & $+$ & $-$ & $1\,867\,613$\\
$3a$ & $-$ & $-$ & $+$ & $1\,867\,613$\\
$3b$ & $-$ & $-$ & $-$ & $1\,867\,613$\\
\bottomrule
\end{tabular}
\end{center}

The SHA-256 digests below identify the formulas and the proof files. In the archive, the
base filename stem is \texttt{theta\_2\_8\_8\_rot1}. Append \texttt{\_sb} for the constrained
formula or \texttt{\_sb\_b} followed by the part label for a branch. The file extensions are
\texttt{.cnf} and \texttt{.lrat}.

\begin{center}
\footnotesize
\begin{tabular}{@{}ll@{\quad}l@{}}
\toprule
part & file & SHA-256\\
\midrule
base & CNF & \texttt{04261b5c82372076e5021c633af04f6b4de534b1023e43dabddc39f9d5f96df2}\\
SB & CNF & \texttt{149bbdf740a109ec8c0c9460529d0de0bc3a265963bb212740a8ff861d55b572}\\
0 & CNF & \texttt{3b275092df74c1d655893cb9c73793217879aa57ee273f4f56420f00f7ed437e}\\
1a & CNF & \texttt{6866635981930569e51f4a38274941c824242db074a813617d49b2b9be970ac2}\\
1b & CNF & \texttt{37cac61249d6d9eb14f48ea798e082f8dfd369c7288bf590632de18f9d817a6d}\\
2a & CNF & \texttt{961d563b440f0b9366af861af8127511d20b2b58546fc54486fb22142238edd9}\\
2b & CNF & \texttt{b745ec332a3ff20a1b92fc51345245ed0800dac45b05379bbef49f14f64fb956}\\
3a & CNF & \texttt{2e26b8b7e97a245969d5297fc0fc689b9cbf2bbc6335c82d08b6c49d3bfac1bf}\\
3b & CNF & \texttt{a2767b47778c67b5ccaaf4ff2b074cfdaf8115f11f7857509a0f7f327262229b}\\
\midrule
0 & LRAT & \texttt{8c3780558e4a0e7d7f3e3949afc6454845d95c82345ec44c48272d0df76a4223}\\
1a & LRAT & \texttt{097e16d2c376d1c88d6f402a84146987a9aa3655c6f3eae9aed74147b4a80088}\\
1b & LRAT & \texttt{49e6a3e89bfcbbdea93e06ff643d21d984cc0ec1a5401df7e8f119ca71b681de}\\
2a & LRAT & \texttt{db5bed086e9e2f828aa511e46bb01f57e9ac47fe0e2abf38bb7a2568d8bad3df}\\
2b & LRAT & \texttt{1b95b07fb29cb9bab95306692dc432bf650cc2faf4f1214bfeb9140289ca851e}\\
3a & LRAT & \texttt{c5a4b19403269e9cabab6c41741d3f350b56968a960274820c96da308bf4b78c}\\
3b & LRAT & \texttt{3dfea621467b4092b0d62e4d7a8d74af0b4afa3cc47f0c637daeafc1c36a1b7b}\\
\bottomrule
\end{tabular}
\end{center}

\end{document}